\documentclass{amsart}
\usepackage{amssymb}
\usepackage[colorlinks,linkcolor=blue,citecolor=blue,urlcolor=blue]{hyperref}

\newtheorem{maintheorem}{Theorem}

\newtheorem{maincorollary}[maintheorem]{Corollary}
\newtheorem{theorem}{Theorem}[section]
\newtheorem{lemma}[theorem]{Lemma}
\newtheorem{corollary}[theorem]{Corollary}
\theoremstyle{definition}
\newtheorem{definition}[theorem]{Definition}
\theoremstyle{remark}
\newtheorem{remark}[theorem]{Remark}

\newcommand{\cS}{\mathcal S}
\newcommand{\Q}{\mathbb Q}
\newcommand{\Z}{\mathbb Z}

\begin{document}

\title{On the Whitehead asphericity conjecture}
\author[L.~Bartholdi]{Laurent Bartholdi}
\address[Laurent Bartholdi]{Institut Camille Jordan, Universit\'e de Lyon~1\newline
  \textnormal{and} Section de Math\'ematiques, Universit\'e de Gen\`eve}
\email{\href{mailto:laurent.bartholdi@gmail.com}{laurent.bartholdi@gmail.com}}

\author[V.~Ionin]{Vasily Ionin}
\address[Vasily Ionin]{Saint Petersburg Department of Steklov Mathematical
  Institute,\newline 27 Fontanka, St.~Petersburg, 191023, Russia}
\email{\href{mailto:ionin.code@gmail.com}{ionin.code@gmail.com}}

\author[A.~Kuzminskiy]{Artem Kuzminskiy}
\author[R.~Mikhailov]{Roman Mikhailov}
\address[Artem Kuzminskiy and Roman Mikhailov]{Saint Petersburg State
  University,\newline 7--9 Universitetskaya Embankment, St.~Petersburg, 199034, Russia}
\email[Artem Kuzminskiy]{\href{mailto:artem.kuzminskiy@yandex.ru}{artem.kuzminskiy@yandex.ru}}

\date{December 14, 2026}

\begin{abstract}
  We prove that every map from a finite connected two-complex with
  vanishing first rational homology to a subcomplex of a contractible
  two-complex is nullhomotopic. Consequently, subcomplexes of aspherical
  two-complexes are aspherical; this proves the Whitehead asphericity
  conjecture. The proof relies on the solvability of nonsingular systems
  of equations over arbitrary groups.
\end{abstract}

\maketitle

\section{Introduction}

A connected CW complex is \emph{aspherical} if its universal cover is
contractible; in dimension two, this means that its second homotopy
group vanishes. Studying how complexes are built by cell attachment led Whitehead to ask in 1941: ``Is any
subcomplex of an aspherical, two-dimensional complex itself
aspherical?''~\cite{Wh41} The assertion that the answer is positive is
known as the \emph{Whitehead asphericity conjecture}.

The conjecture is closely tied to knot theory. The complement of a knot in
the $3$-sphere, and more generally of a ribbon disc in the $4$-ball, has
the homotopy type of a two-dimensional complex that becomes contractible
when a single cell is attached to it~\cite{Ho85}. Knot complements are
aspherical by a theorem of Papakyriakopoulos~\cite{Pa}, but for ribbon
disc complements this had remained open. The conjecture
was proved, under assumptions on the fundamental group of the
subcomplex, by Cockcroft~\cite{Co}, Adams~\cite{Ad} and
Howie~\cite{Ho82}. Howie's theorem covers the case in which that group is
\emph{locally indicable}: each of its nontrivial finitely generated
subgroups has a quotient isomorphic to $\Z$. We refer to the
survey~\cite{Bo} of Bogley for a detailed account.

Throughout, \emph{complexes} are CW complexes of dimension at most two;
their cells are called \emph{vertices}, \emph{edges} and \emph{faces}.
Homology has rational coefficients unless indicated otherwise. We prove
the conjecture, in the following stronger form.

\begin{maintheorem}\label{thm:main}
  Let $X$ be a finite connected complex with $H_1(X)=0$. Then every map
  from $X$ to a subcomplex of a contractible complex is nullhomotopic.
\end{maintheorem}

\begin{maincorollary}\label{cor:S}
  Every connected subcomplex of a contractible complex is aspherical,
  and its fundamental group is locally indicable.
\end{maincorollary}

\begin{maincorollary}\label{cor:whitehead}
  Let $K$ be a connected subcomplex of an aspherical complex $L$. Then
  $K$ is aspherical, and the kernel of the natural map
  $\pi_1(K)\to\pi_1(L)$ is locally indicable.
\end{maincorollary}

The first assertion of Corollary~\ref{cor:whitehead} is the
Whitehead asphericity conjecture. Corollary~\ref{cor:S} shows that
ribbon disc complements are aspherical, and that the hypothesis of
Howie's theorem always holds for subcomplexes of contractible
complexes. By a theorem of Bestvina and
Brady~\cite[Theorem~8.7]{BB}, the Whitehead asphericity conjecture
implies that the Eilenberg--Ganea conjecture fails: some group of
cohomological dimension two has no two-dimensional classifying space.
This failure was already known: a counterexample, which is one of the
groups introduced by Bestvina and Brady, is given in the
preprint~\cite{OAIa}. On
the second assertion of Corollary~\ref{cor:whitehead}, see the
discussion following Question~3.10 in the article~\cite{Iv} of Ivanov.

Consider a chain $K_0\subsetneq K_1\subsetneq\cdots$ of connected
complexes in which every inclusion induces the zero map on second
homotopy groups. If the chain is infinite, then its union is aspherical,
and therefore so is $K_0$, by Corollary~\ref{cor:whitehead}. Finite
chains behave differently: a connected complex is the first term of such
chains of every finite length if and only if it has a connected acyclic
regular cover~\cite{BM}, and some finite complexes that are not
aspherical have such a cover. Finally, the analogous question for Lie
algebras has a negative answer: over every field, there are aspherical
presentations of Lie algebras with subpresentations that are not
aspherical~\cite{Mi}.

The proof of Theorem~\ref{thm:main} uses only three properties of the
class of subcomplexes of contractible complexes, stated in
Lemma~\ref{lem:S}: this class is closed under passing to subcomplexes and under homotopy equivalence, and its finite connected
members with positive Euler characteristic are contractible. Group theory
enters through the third property only: it follows from the solvability
of nonsingular systems of equations over arbitrary groups, which was
conjectured by Howie~\cite{Ho81} and recently established in the
preprint~\cite{OAIb}. The rest of the argument is elementary. We bring a
hypothetical map that is not nullhomotopic into a combinatorial form
$X\to Y$ in which $Y$ has a single vertex, and choose one that is minimal
in a suitable sense. Minimality restricts the link of the vertex of $Y$,
by Whitehead's cut-vertex argument~\cite{Wh36} and by a splitting of
edges. A count of the ends of the edges of $X$ then shows that the
union $P$ of the closed faces of $X$ satisfies $\chi(P)\le 0$, whereas
$H_1(X)=0$ forces $\chi(P)>0$.

\subsection*{Formal verification}
The main theorem has been formally verified in Lean~4 \cite{BIKM},
including the solvability theorem of the preprint~\cite{OAIb} on which
its proof relies.

\subsection*{Acknowledgements}
We thank Artem Semidetnov for useful discussions.

\subsection*{AI use statement}
ChatGPT~6.3 Astra was used to assist with the proof of the main results
and the preparation of an initial draft of the manuscript.

\section{Subcomplexes of contractible complexes}

We denote by $\cS$ the class of all subcomplexes of contractible
complexes; they need be neither finite nor connected.

We shall repeatedly use the following standard fact, which we call the
\emph{gluing lemma}; see~\cite[\S7.5]{Br}. Let $A$ be a subcomplex of a
complex $L$, and let $g\colon A\to B$ be a cellular map to a complex $B$.
Write $L\cup_g B$ for the complex obtained from the disjoint union of $L$
and $B$ by identifying each point $a$ of $A$ with $g(a)$; it contains $B$
as a subcomplex. If $g$ is a homotopy equivalence, then so is the natural
map $L\to L\cup_g B$. For $B$ a point, this says that collapsing a
contractible subcomplex is a homotopy equivalence.

\begin{lemma}\label{lem:S}
  \begin{enumerate}
  \item[(a)] Every subcomplex of a complex in $\cS$ is in $\cS$.
  \item[(b)] Every complex homotopy equivalent to a complex in $\cS$ is
    in $\cS$.
  \item[(c)] Every finite connected complex in $\cS$ with positive Euler
    characteristic is contractible.
  \end{enumerate}
  In particular, no face of a complex in $\cS$ is attached by a constant
  map.
\end{lemma}
\begin{proof}
  Assertion (a) is clear.

  (b) Consider a subcomplex $A$ of a contractible complex $L$, and a
  homotopy equivalence $g\colon A\to B$, which we may assume to be
  cellular. By the gluing lemma, $L\cup_g B$ is contractible, and it
  contains $B$ as a subcomplex.

  (c) Consider a finite connected subcomplex $A$ of a contractible
  complex $L$, with $\chi(A)>0$. Every cellular $2$-cycle of $A$ is a
  $2$-cycle of $L$, hence vanishes; so $\chi(A)=1-\dim H_1(A)$ and
  therefore $H_1(A)=0$. The exact sequence of the pair then gives
  $H_2(L,A)=0$.

  Collapsing a maximal tree of $L$ that contains a maximal tree of $A$,
  we may assume that $L$ has a single vertex. Then $L$ is obtained from
  $A$ by attaching edges, which adjoin free generators to
  $G:=\pi_1(A)$, and then faces, each of which imposes a relation $w=1$
  for some $w$ in the free product of $G$ with the free group on the new
  edges. The exponent sums of the new edges in $w$ are the coefficients
  of the boundary of the corresponding face in the cellular chain complex
  of the pair $(L,A)$. This boundary map is injective because
  $H_2(L,A)=0$; so the exponent-sum vectors of the relations are linearly
  independent. By Theorem~1 and Remark~5.1 of the preprint~\cite{OAIb},
  the natural map from $G$ to $\pi_1(L)=1$ is then injective. Thus $A$ is
  simply connected with $H_2(A;\Z)=0$, and is therefore contractible, by the
  theorems of Hurewicz and Whitehead~\cite[Corollary~4.33]{Ha}.

  Finally, the closure of a face attached by a constant map is a sphere:
  a finite connected complex of Euler characteristic $2$ that is not
  contractible. By (a) and (c), it is not contained in a complex in
  $\cS$.
\end{proof}

\section{Reductions}

This section reduces a putative counterexample to
Theorem~\ref{thm:main} to a \emph{minimal} one: a combinatorial map to a
complex with a single vertex that is extremal with respect to the
boundary lengths of the faces and the number of edges of its target; see
Definition~\ref{def:simpler} and Lemma~\ref{lem:minimal}.

A complex is \emph{combinatorial} if each of its faces is attached along
a closed edge path, called its \emph{boundary path}, which traverses at
least one edge. A map $f\colon X\to Y$ between combinatorial complexes is
\emph{combinatorial} if it maps every open cell of $X$ homeomorphically
onto an open cell of $Y$ and is induced, on every closed face, by a
homeomorphism between the discs parametrizing that face and its image.
Then $f$ maps the boundary path of each face of $X$, edge by edge, to the
boundary path of its image; and the preimage of a subcomplex of $Y$ is a
subcomplex of $X$. A map is \emph{essential} if it is not nullhomotopic.

\begin{definition}\label{def:cex}
  A combinatorial map $f\colon X\to Y$ is a \emph{counterexample} if it
  is essential, $X$ is a finite connected complex with $H_1(X)=0$, and
  $Y$ is a finite connected complex in $\cS$. It is \emph{reduced} if
  $Y$ has a single vertex.
\end{definition}

In a counterexample, $X$ has at least one face: indeed a finite connected graph with
vanishing first homology is a tree, and every map from a tree is
nullhomotopic.

\begin{definition}\label{def:simpler}
  Let $f\colon X\to Y$ be a reduced counterexample. For $d\ge1$, the
  \emph{level} $Y_d$ is the subcomplex of $Y$ consisting of its vertex,
  of the faces that are the image of at least $d$ faces of $X$, and of
  the edges on their boundary paths. The \emph{length} of $Y_d$ is the
  sum of the lengths of the boundary paths of its faces.

  A reduced counterexample $f'\colon X'\to Y'$ is \emph{simpler} than
  $f$ if, for the largest $d$ at which $Y'_d$ and $Y_d$ differ in length
  or in number of edges, either $Y'_d$ is shorter than $Y_d$, or they
  have the same length and $Y'_d$ has more edges. A reduced
  counterexample is \emph{minimal} if no reduced counterexample is
  simpler.
\end{definition}

Note that $Y_1\supseteq Y_2\supseteq\cdots$, that $Y_1$ has a face, and
that $Y_d$ has no face when $d$ is large.

\begin{lemma}[Collapsing]\label{lem:collapse}
  Let $f\colon X\to Y$ be a counterexample, and let $A$ be a contractible
  subcomplex of $Y$. Let $X_A$ be the quotient of $X$ in which each
  component of $f^{-1}(A)$ is collapsed to a point. Then the induced map
  $f_A\colon X_A\to Y/A$ is a counterexample.

  The faces of $Y/A$ are the faces of $Y$ outside $A$; each of them has
  as many preimages in $X_A$ as in $X$, and its boundary path is obtained
  by deleting the edges of $A$ from its boundary path in $Y$.
\end{lemma}
\begin{proof}
  The quotient map $Y\to Y/A$ is a homotopy equivalence; so $Y/A$ belongs
  to $\cS$ by Lemma~\ref{lem:S}(b), and $f_A$ is essential because its
  composition with the quotient map $X\to X_A$ is the composition of $f$
  with a homotopy equivalence. The subcomplexes of $X$ that are collapsed
  are connected, so the quotient map $X\to X_A$ is surjective on
  fundamental groups; thus $X_A$ is a finite connected complex with
  $H_1(X_A)=0$.

  The description of the faces of $Y/A$ is clear. By Lemma~\ref{lem:S},
  their boundary paths traverse at least one edge. Therefore $Y/A$ and
  $X_A$ are combinatorial complexes, and so is the map $f_A$: the disc
  parametrizing a face remains a disc when the arcs of its boundary
  mapped to $A$ are collapsed.
\end{proof}

\begin{lemma}\label{lem:reduce}
  If Theorem~\ref{thm:main} fails, then there exists a reduced
  counterexample.
\end{lemma}
\begin{proof}
  Consider an essential map $f\colon X\to Y$ with $X$ finite, connected,
  $H_1(X)=0$, and $Y$ in $\cS$. The image of $f$ lies in a finite
  connected subcomplex of $Y$, in which $f$ remains essential; so we may
  assume by Lemma~\ref{lem:S}(a) that $Y$ is finite and connected. Finite
  complexes are homotopy equivalent to finite simplicial complexes of
  dimension at most two~\cite[Theorem~2C.5]{Ha}; so we may assume, using
  Lemma~\ref{lem:S}(b), that $X$ and $Y$ are simplicial and, after
  subdividing $X$, that $f$ is a simplicial map.

  Let $X'$ be the quotient of $X$ by the equivalence relation generated
  by declaring two points equivalent whenever they lie in a common
  simplex and have the same image under $f$. Thus each simplex of $X$ is
  collapsed along the fibres of $f$, and $X'$ is a finite combinatorial
  complex whose open cells are the images of the open simplices of $X$ on
  which $f$ is injective. The map $f$ induces a combinatorial map
  $f'\colon X'\to Y$, which is essential because $f$ factors through it.
  The preimage in $X$ of a vertex of $X'$ is a component of the preimage
  of a vertex of $Y$, and every edge of $X'$ is the image of an edge of
  $X$. So every edge loop in $X'$ lifts to a loop in $X$, and
  $H_1(X')=0$. Therefore $f'$ is a counterexample.

  Applying Lemma~\ref{lem:collapse} to $f'$ and a maximal tree of $Y$
  yields a reduced counterexample.
\end{proof}

\begin{lemma}\label{lem:minimal}
  If Theorem~\ref{thm:main} fails, then there exists a minimal
  counterexample.
\end{lemma}
\begin{proof}
  By Lemma~\ref{lem:reduce}, it suffices to show that there is no
  infinite sequence of reduced counterexamples each of which is simpler
  than the previous one. Along such a sequence, the highest level that
  has a face cannot rise, so it is eventually constant, say equal to
  $D$. From then on the length of the level $D$ cannot increase, so it is
  eventually constant; and then its number of edges, which cannot
  decrease and is bounded by its length, is eventually constant. The same
  argument applies successively to the levels $D-1,\dots,1$. So, from
  some point on, consecutive counterexamples have the same lengths and
  numbers of edges at all levels, and none is simpler than the previous
  one.
\end{proof}

\section{Turn graphs}

Every edge of a complex has two ends, called its \emph{darts}. Let
$f\colon X\to Y$ be a reduced counterexample. We call the edges of $Y$
\emph{letters}; each letter $x$ runs from a dart $x^-$ to a dart $x^+$. The boundary path of a
face of $Y$ is a cyclic word in the letters and their inverses, defined
up to inversion, called its \emph{boundary word}.

Between two cyclically consecutive terms of a boundary word, each a
letter or the inverse of a letter, the word passes through the vertex of
$Y$: it arrives through a dart $i$ of the first term and leaves
through a dart $j$ of the second. We say that it makes the
\emph{turn} $\{i,j\}$; for instance, $xy$ makes the turn $\{x^+,y^-\}$,
and $xy^{-1}$ makes the turn $\{x^+,y^+\}$. The inverse word makes the
same turns. Each occurrence of a letter in a boundary word has a turn at
each of its two darts.

For $d\ge1$, the \emph{turn graph} $\Gamma_d$ has as vertices the
darts of $Y_d$, and as edges the turns made by the
boundary words of $Y_d$, by which we mean those of its faces. Up to
multiplicity of edges, it is the link of the vertex of $Y_d$, also known
as its Whitehead graph. Each $\Gamma_{d+1}$ is a
subgraph of $\Gamma_d$. For a dart $i$, we denote by $\Gamma_d-i$
the graph obtained from $\Gamma_d$ by removing the vertex $i$ and the
edges at $i$.

Finally, $f$ maps each dart of $X$ to a dart of $Y$, which we call its
\emph{label}. Two darts that meet at a corner of a face of $X$ are
labelled by the two darts of a turn made by the boundary word of the image of that face.

\begin{lemma}\label{lem:letters}
  Assume that $f$ is minimal. Then, for every $d$, more than $m$ letters
  occur in the boundary words of any $m\ge1$ faces of $Y_d$.
\end{lemma}
\begin{proof}
  Suppose that at most $m$ letters occur in the boundary words of some
  $m\ge1$ faces of $Y_d$. With these letters and the vertex, the faces
  form a finite connected subcomplex $A$ of $Y$ with $\chi(A)>0$; it is
  contractible by Lemma~\ref{lem:S}(a,c). Consider the reduced
  counterexample $f_A\colon X_A\to Y/A$ of Lemma~\ref{lem:collapse}. Each
  of its levels $(Y/A)_h$ is obtained from $Y_h$ by removing the faces in
  $A$ and deleting the letters of $A$ from the remaining boundary words.
  So $(Y/A)_h$ is at most as long as $Y_h$; if it has the same length,
  then nothing was removed or deleted and it has the same number of
  letters; and it is shorter if $h=d$. Thus $f_A$ is simpler than $f$, a
  contradiction.
\end{proof}

\begin{lemma}\label{lem:cut}
  Assume that $f$ is minimal, and let $i$ and $j$ be the two darts
  of a letter of $Y_d$. Then all neighbours of $i$ in $\Gamma_d$ belong to
  the component of $\Gamma_d-i$ that contains $j$.
\end{lemma}
\begin{proof}
  Let $C$ be the set of darts in the component of $\Gamma_d-i$
  containing $j$, and say that a turn \emph{crosses} if exactly one
  of its two darts belongs to $C$. Since $C$ is a component of
  $\Gamma_d-i$,
  \begin{equation}\label{eq:cross}
    \text{every crossing turn of $\Gamma_d$ has the form $\{i,c\}$ with $c\in C$.}
  \end{equation}

  Let $\widehat Y$ be the complex obtained from $Y$ by splitting its
  vertex into two vertices joined by a new edge $t$: the darts in
  $C$ are attached to one of the new vertices and all other darts to
  the other one, and the boundary path of each face is completed by a
  passage through $t$ at each crossing turn. Let $\widehat X$ be obtained
  from $X$ in the same manner: each vertex $v$ is split into two vertices
  joined by a new edge $t_v$, and the darts at $v$ are distributed
  according to whether their label belongs to $C$. Then $f$ induces a
  combinatorial map $\hat f\colon\widehat X\to\widehat Y$ sending every
  $t_v$ to $t$. Collapsing $t$ and all the $t_v$ recovers $f$, and these
  collapses are homotopy equivalences; so $\hat f$ is a counterexample,
  by Lemma~\ref{lem:S}(b).

  Let $a$ be the letter with darts $i$ and $j$. In $\widehat Y$ it
  joins the two vertices, because $C$ contains $j$ but not $i$.
  Collapsing it, we obtain by Lemma~\ref{lem:collapse} a reduced
  counterexample $f'\colon X'\to Y'$. The faces of $Y'$ are those of $Y$,
  with the same numbers of preimages; their boundary words are obtained
  by inserting $t$ or $t^{-1}$ at each crossing turn and deleting all
  occurrences of $a$.

  Consider $h\ge d$. By~\eqref{eq:cross}, every crossing turn made by a
  boundary word of $Y_h$ is the turn at the dart $i$ of exactly one
  occurrence of $a$. So, in passing from $Y_h$ to $Y'_h$, the inserted
  letters are matched injectively with deleted ones, and $Y'_h$ is at
  most as long as $Y_h$. If they have the same length, then all
  occurrences of $a$ are matched; so $Y'_h$ is $Y_h$ with $a$ renamed
  $t$, and has the same number of letters. Since $f'$ is not simpler than
  $f$, the levels $Y'_d$ and $Y_d$ have the same length. Therefore every
  turn at $i$ in $\Gamma_d$ crosses, which means that its other dart
  belongs to $C$.
\end{proof}

\begin{corollary}\label{cor:gamma}
  Assume that $f$ is minimal, and let $F_d$ denote the number of faces of
  $Y_d$. Then, for every $d$,
  \begin{enumerate}
  \item[(a)] the graph $\Gamma_d$ has no loop, and none of its components
    has a cut vertex;
  \item[(b)] the two darts of each letter of $Y_d$ lie in the same
    component of $\Gamma_d$;
  \item[(c)] if at most two darts are removed from each component of
    $\Gamma_d$, then at least $2F_d$ darts remain.
  \end{enumerate}
\end{corollary}
\begin{proof}
  Let $i$ and $j$ be the two darts of a letter of $Y_d$. This letter
  occurs in a boundary word of $Y_d$, which makes a turn at $i$; so $i$
  has a neighbour. By Lemma~\ref{lem:cut}, all neighbours of $i$ lie in the
  same component of $\Gamma_d-i$ as $j$. Hence $i$ is not its own
  neighbour; it lies in the same component of $\Gamma_d$ as $j$; and
  removing $i$ from that component leaves a connected graph, because each
  of its vertices is joined to a neighbour of $i$ by a path avoiding $i$.
  This proves (a) and~(b).

  Two consecutive terms of a boundary word of $Y_d$ have adjacent
  darts, and the two darts of a letter lie in the same
  component by (b). So the darts of all letters of a face lie in
  one component. Hence each component consists of the darts of the
  letters occurring in the boundary words of some faces, at least one;
  by Lemma~\ref{lem:letters} there are more such letters than such
  faces. So a component whose letters occur on $m$ faces has at least
  $2m+2$ darts, and (c) follows by summing over the components.
\end{proof}

\section{Simultaneous \texorpdfstring{$st$}{st}-ordering}

We derive here a purely graph-theoretical result, Lemma~\ref{lem:order},
which will be applied to the turn graphs in the proof of
Theorem~\ref{thm:main}. All graphs are finite. A \emph{cut vertex}
of a graph is a vertex whose removal increases the number of components.
For a set $W$ of vertices of a graph $D$, we write $D[W]$ for the
subgraph that it induces, and we say that the vertices of $W$ are
\emph{connected} if any two of them are joined by a path in $D[W]$.

\begin{lemma}\label{lem:pendant}
  Let $D$ be a connected graph without cut vertex, and let $W$ be a
  proper subset of its vertices; assume that the vertices of $W$ are
  connected. Call a nonempty subset $U$ of $W$ \emph{pendant} if at most
  one vertex of $W\setminus U$ has a neighbour in $U$, and let $U$ be a
  minimal pendant set. Then
  \begin{enumerate}
  \item[(a)] for every $u\in U$, the vertices of $W\setminus\{u\}$ are
    connected;
  \item[(b)] some vertex of $U$ has a neighbour outside $W$.
  \end{enumerate}
\end{lemma}
\begin{proof}
  Every vertex of $W\setminus U$ is joined, inside $W\setminus U$, to a
  vertex having a neighbour in $U$: follow a path in $D[W]$ towards $U$
  up to the point where it enters $U$. There is at most one such vertex,
  so the vertices of $W\setminus U$ are connected.

  (a) If the vertices of $W\setminus\{u\}$ were not connected, then
  $D[W\setminus\{u\}]$ would have several components; one of them, say
  with vertex set $K$, would be disjoint from
  $W\setminus U$, namely contained in $U\setminus\{u\}$. No vertex of $W\setminus K$ other than
  $u$ has a neighbour in $K$; so $K$ would be a pendant set properly
  contained in $U$.

  (b) Assume that no vertex of $U$ has a neighbour outside $W$. Since $D$
  is connected, some vertex $x$ outside $U$ has a neighbour in $U$; it
  belongs to $W\setminus U$, and is the only such vertex. Then every path
  from $U$ to the complement of $W$ passes through $x$, so that $x$ is a
  cut vertex of $D$.
\end{proof}

For a single graph, the order in the following lemma is known as an
$st$-ordering, or $st$-numbering, and its existence is
classical~\cite{LEC}.

\begin{lemma}\label{lem:order}
  Let $\Gamma_1\supseteq\Gamma_2\supseteq\dots\supseteq\Gamma_n$ be
  graphs, each a subgraph of the previous one, none of whose components
  has a cut vertex. Then the vertices of $\Gamma_1$ can be totally
  ordered in such a way that, in every component of every $\Gamma_d$,
  each vertex except the first has an earlier neighbour, and each vertex
  except the last has a later neighbour.
\end{lemma}
\begin{proof}
  We colour the vertices of $\Gamma_1$ black one after the other, starting
  with all of them white, and order them by the time at which they turn
  black. By a \emph{block} we mean a component of one of the graphs
  $\Gamma_d$. Throughout, we maintain the following \emph{invariant},
  which holds at the start: in every block, the white vertices are
  connected.

  Suppose that some vertices are still white. We shall find a white
  vertex $u$ such that, for every block $D$ containing $u$,
  \begin{enumerate}
  \item[(i)] the white vertices of $D$ other than $u$ are connected;
  \item[(ii)] if $D$ has a black vertex, then $u$ has a black neighbour
    in $D$.
  \end{enumerate}
  We then colour $u$ black. The invariant is preserved, by~(i). In each block $D$ containing $u$, by (ii) the vertex $u$ has an
  earlier neighbour unless it is the first vertex of $D$;
  and by the invariant, before $u$ was coloured it had a white neighbour
  in $D$, which will come later in the order, unless it was the last
  white vertex of $D$. So the resulting order is as required.

  To find $u$, we construct white vertices $u_0,u_1,\dots$ and sets
  $U_0\supseteq U_1\supseteq\cdots$ of white vertices with $u_d\in U_d$.
  Start with an arbitrary white vertex $u_0$ and the set $U_0$ of all
  white vertices. For $d\ge1$, let $D_d$ be the component of $\Gamma_d$
  containing $u_{d-1}$. If there is no such component, or if it has no
  black vertex, then we stop and set $u:=u_{d-1}$. Otherwise, let $W_d$
  be the set of white vertices of $D_d$. By the
  invariant, Lemma~\ref{lem:pendant} applies to $D_d$ and $W_d$. The set
  $U_{d-1}\cap W_d$ contains $u_{d-1}$, and it is pendant: this is clear if $d=1$, when it equals
  $W_1$; and if $d\ge2$, then $D_d\subseteq D_{d-1}$ because $\Gamma_d$ is a
  subgraph of $\Gamma_{d-1}$, so a vertex of
  $W_d\setminus U_{d-1}$ having a neighbour in $U_{d-1}\cap W_d$ is a
  vertex of $W_{d-1}\setminus U_{d-1}$ having a neighbour in $U_{d-1}$,
  and there is at most one. We choose a minimal pendant set
  $U_d\subseteq U_{d-1}\cap W_d$ and, by Lemma~\ref{lem:pendant}(b), a
  vertex $u_d\in U_d$ having a black neighbour in $D_d$.

  Suppose that the construction stops with $u=u_m$, and let $D$ be a
  component of $\Gamma_d$ containing $u$. If $d\le m$, then $D=D_d$,
  because $u\in U_m\subseteq U_d\subseteq D_d$; so (i) holds by
  Lemma~\ref{lem:pendant}(a), and (ii) holds because the black neighbour
  of $u=u_m$ in $D_m$ is also a neighbour of $u$ in $\Gamma_d$. If $d>m$,
  then $D$ is contained in the component of $\Gamma_{m+1}$ containing
  $u$, which has no black vertex; so (ii) holds vacuously, and (i) holds because
  $D$ has no cut vertex.
\end{proof}

\section{Counting darts}

Let $f\colon X\to Y$ be a minimal counterexample, and fix a total order
on the darts of $Y_1$. Let $P$ be the union of the closed faces of $X$.
Two darts of $P$ that meet at a corner of a face are called
\emph{partners}; their labels are different, because $\Gamma_1$
has no loop by Corollary~\ref{cor:gamma}(a). We call a dart of $P$
\emph{marked} if it has a partner with an earlier label and a partner
with a later label.

\begin{lemma}\label{lem:split}
  If a dart $i$ of $Y_d$ has, in $\Gamma_d$, both an earlier and a later
  neighbour, then at least $d$ darts labelled $i$ are marked.
\end{lemma}
\begin{proof}
  Let $a$ be the letter of which $i$ is a dart. An occurrence of
  $a$ in a boundary word of $Y_1$ makes a turn $\{i,j\}$ at its dart $i$;
  we call the occurrence \emph{early} if $j$ is earlier than $i$, and
  \emph{late} if $j$ is later. Likewise, a passage of the boundary path
  of a face of $X$ through an edge $e$ mapped to $a$ is \emph{early} or
  \emph{late} according to the occurrence of $a$ to which $f$ maps it;
  this is decided by the label of the partner, at the corresponding
  corner, of the dart of $e$ labelled $i$. So this dart is marked precisely
  if $e$ has both early and late passages.

  Let $Y'$ be obtained from $Y$ by adding a letter $z$ and a face $B$
  with boundary word $az^{-1}$, and then replacing $a$ by $z$ at its
  early occurrences in the boundary words of $Y_1$. Let $X'$ be obtained
  from $X$ as follows: for each edge $e$ mapped to $a$ that has both
  early and late passages, add an edge $e'$ parallel to $e$ and a face
  bounded by $e$ and $e'$, and reroute through $e'$ the early passages
  through $e$. Let $f'\colon X'\to Y'$ agree with $f$ on the cells of
  $X$, except that the edges mapped to $a$ having early but no late
  passages are now mapped to $z$; and let it map the new edges to $z$ and
  the new faces to $B$. This is a combinatorial map.

  Let $p\colon Y'\to Y$ be the map that folds $B$ onto $a$, sending $z$
  to $a$, and is the identity on the other open cells; and let
  $q\colon X'\to X$ fold each new face onto the corresponding edge $e$ in
  the same manner. Then $p\circ f'=f\circ q$. The union of $B$ and the
  edges of $Y'$ is a subcomplex that collapses onto the $1$-skeleton of
  $Y$, and $p$ restricts to a retraction of the former onto the latter,
  which is therefore a homotopy equivalence. Since $Y$ is obtained by
  gluing $Y'$ to the $1$-skeleton of $Y$ along this restriction, $p$ is a
  homotopy equivalence by the gluing lemma; and so is $q$, for the same
  reason. Hence $Y'$ belongs to $\cS$ by Lemma~\ref{lem:S}(b), the map $f'$ is
  essential, and it is a reduced counterexample.

  The face $B$ has one preimage for each marked dart labelled $i$. Suppose
  that there are fewer than $d$ of them, and consider $h\ge d$. Then $B$
  does not belong to $Y'_h$, so $Y'_h$ is $Y_h$ with the early
  occurrences of $a$ renamed $z$: it has the same length as $Y_h$, and
  at least as many letters. Moreover, $Y_d$ has both early and late
  occurrences of $a$, because $i$ has an earlier and a later neighbour in
  $\Gamma_d$; so $Y'_d$ has one letter more than $Y_d$. Thus $f'$ is
  simpler than $f$, a contradiction.
\end{proof}

\begin{proof}[Proof of Theorem~\ref{thm:main}]
  Assume that the theorem fails. By Lemma~\ref{lem:minimal}, there is a
  minimal counterexample $f\colon X\to Y$. As above, let $P$ be the
  union of the closed faces of $X$; say that it has $V$ vertices, $E$ edges and $F$
  faces. Since $X$ is obtained from $P$ by adding vertices and edges
  only, $H_2(X,P)=0$, so $H_1(P)$ embeds in $H_1(X)=0$. Thus
  \[V-E+F=\chi(P)=\dim H_0(P)+\dim H_2(P)>0.\]

  The graphs $\Gamma_d$ satisfy the hypotheses of Lemma~\ref{lem:order},
  by Corollary~\ref{cor:gamma}(a); we order the darts of $Y_1$
  accordingly, and mark darts as above. Each vertex of $P$ lies at a
  corner of a face, where two darts with different labels meet. Among the
  darts at that vertex, those with the earliest label are not marked, and
  neither are those with the latest label. Hence at most $2E-2V$ darts
  are marked.

  Let $I_d$ be the set of darts of $Y_d$ that are neither the first nor
  the last in their component of $\Gamma_d$; then $\#I_d\ge 2F_d$ by
  Corollary~\ref{cor:gamma}(c). By the choice of
  the order and Lemma~\ref{lem:split}, at least $d$ darts labelled $i$ are
  marked whenever $i\in I_d$. So each dart $i$ belongs to $I_d$ for
  at most as many values of $d$ as there are marked darts labelled $i$.
  Finally, a face of $Y$ with $k$ preimages belongs to exactly
  $Y_1,\dots,Y_k$, so the $F_d$ sum to $F$. Altogether,
  \[2F=\sum_{d\ge1}2F_d\le\sum_{d\ge1}\#I_d\le\#\{\text{marked darts}\}\le 2E-2V,\]
  which contradicts $V-E+F>0$.
\end{proof}

\section{Consequences}

\begin{proof}[Proof of Corollary~\ref{cor:S}]
  Let $Y$ be a connected complex in $\cS$. By Theorem~\ref{thm:main}
  applied to the sphere, $\pi_2(Y)=0$. The universal cover of $Y$ is
  therefore simply connected with trivial second homotopy group; it is
  acyclic by Hurewicz's theorem and for dimension reasons, hence
  contractible~\cite[Theorem~4.32 and Corollary~4.33]{Ha}. So $Y$ is aspherical.

  Consider a nontrivial subgroup of $\pi_1(Y)$, generated by $s$
  elements, that has no quotient isomorphic to $\Z$. Its abelianization
  is finite, so the exponent-sum vectors of the relations between its
  generators span $\Q^s$. Choose $s$ relations with linearly independent
  vectors. Their presentation complex $X$ is finite and connected, with
  $H_1(X)=0$; and there is a map $X\to Y$ that sends the edges of $X$ to
  loops representing the generators, hence is not trivial on fundamental
  groups. This contradicts Theorem~\ref{thm:main}.
\end{proof}

\begin{proof}[Proof of Corollary~\ref{cor:whitehead}]
  The universal cover of $L$ is contractible; so each component
  $\widetilde K$ of the preimage of $K$ in it belongs to $\cS$. It is a
  covering of $K$, with fundamental group the kernel of
  $\pi_1(K)\to\pi_1(L)$. So $\pi_2(K)=\pi_2(\widetilde K)$, and
  Corollary~\ref{cor:S} applies to $\widetilde K$.
\end{proof}

\begin{remark}\label{rem:towers}
  Let $\mathcal T$ be the class of complexes obtained from complexes in
  $\cS$ by repeatedly passing to subcomplexes and to connected infinite
  cyclic coverings. The conclusions of Theorem~\ref{thm:main}, hence of
  Corollary~\ref{cor:S}, hold for all complexes $Y$ in $\mathcal T$.
  Indeed, they pass to coverings of $Y$ by lifting nullhomotopies. They also pass to subcomplexes $Y'$ of $Y$: a map $X\to Y'$ as in the
  theorem is nullhomotopic in $Y$, so it lifts to the universal cover of
  a component of $Y$, with image in the preimage of $Y'$; this preimage
  belongs to $\cS$ because the components of $Y$ are aspherical, and
  Theorem~\ref{thm:main} applies to the lift.

  Moreover $H_2(Y;\Z)=0$ for all $Y$ in $\mathcal T$. This holds in $\cS$, and clearly
  passes to subcomplexes. It also passes to an infinite cyclic covering
  $\overline Y$ of $Y$, with deck transformation $t$: a $2$-cycle of
  $\overline Y$ projects to a $2$-cycle of $Y$, which vanishes, so it
  has the form $(t-1)c$; and $c$ is again a cycle, since $t-1$ acts
  injectively on chains. So the $2$-cycle is divisible by all powers of
  $t-1$, and vanishes because chains are finite sums of cells. It follows that Lemma~\ref{lem:S}(c) extends to
  $\mathcal T$: a finite connected complex in $\mathcal T$ with
  positive Euler characteristic has vanishing first homology, so its
  identity map is nullhomotopic.
\end{remark}

\enlargethispage{3\baselineskip}

\end{document}